\documentclass[11pt,a4paper]{article}
\usepackage[margin=25mm]{geometry}
\usepackage{amsmath,amsthm,amssymb,microtype}
\usepackage[colorlinks=true,allcolors=blue]{hyperref}
\newtheorem{theorem}{Theorem}[section]
\newtheorem{lemma}[theorem]{Lemma}
\numberwithin{equation}{subsection}
\newcommand{\ind}{\mathbf{1}_{\{h=0\}}}
\title{Weighted Lattice Paths and Recurrence Relations for\\ Young Tableaux with Walls}
\author{Jiahang Liu$^{*}$\\[2mm]
\small $^{*}$School of Mathematical Sciences,\\
\small Capital Normal University, Beijing 100048, P.R.~China\\
\small Email address: \url{jiahang-liu@foxmail.com}}
\date{December 14, 2026}
\begin{document}
\maketitle

\begin{abstract}
Lin, Liu, Liu, Liu, and Xin obtained two recurrences
for the enumeration of Young tableaux with walls,
one involving a triple sum and the other only two terms.
We derive the latter from the former using weighted
lattice paths, thereby answering their Problem~5.2.
The Fuchs--Yu identity follows as a consequence.
\end{abstract}


\section{Introduction}
Banderier, Marchal, and Wallner~\cite{bmw} introduced Young tableaux with walls by omitting the usual comparison between two adjacent entries whenever a wall separates their cells. Banderier and Wallner~\cite{bw} studied tableaux with periodic walls. For two families of such tableaux, Liu, Liu, and Xin~\cite{llx} obtained recurrences and results on differential transcendence.

We use the French convention, with the rows numbered from bottom to top. For $0\le k\le n$, let $a_{n,k}$ be the number of tableaux of shape $(n,n,k)$ with a wall between each pair of adjacent cells in the bottom row. For $b_{n,k}$ we start with the shape $(n,n,n)$ and the same walls. We delete $n-k$ cells from the bottom row, leaving the other cells in their original columns, and sum the numbers of tableaux over all choices of the deleted cells. In both cases the entries $1,\ldots,2n+k$ occur once each and increase along rows from left to right and up columns, except across a wall. We set $a_{0,0}=b_{0,0}=1$ and take both arrays to be zero outside $0\le k\le n$.
Lin et al.~\cite{lin} proved the Fuchs--Yu identity relating $a_{n,k}$ and $b_{n,k}$. Through the bijection of Chang et al.~\cite{chang}, this identity is related to the conjecture of Pons and Batle~\cite{pb} on tree-child networks. Liu, Wallner, and Yu~\cite{lwy} studied tableaux with walls and holes by means of decorated Dyck paths. More recently, Lin, Liu, and Liu~\cite{lll} proved a weighted symmetry that includes the Fuchs--Yu identity as a special case.
Two rather different recurrences for $b_{n,k}$ appear in~\cite{lin}. The one in Theorem~4.1 of that paper was obtained by inclusion--exclusion on linear extensions and involves a triple sum. The one in Corollary~1.2 expresses $b_{n,k}$ in terms of $b_{n,k-1}$ and $b_{n-1,k}$ alone. Lin et al.\ asked in Problem~5.2 whether the triple sum implies the two-term recurrence or the Fuchs--Yu identity.

In this paper, we give an affirmative answer to this question.
In Section~2, we introduce a weighted lattice path model and show
that the coefficients of the excursion generating function satisfy
the same triple-sum recurrence and initial condition as $b_{n,k}$.
In Section~3, we derive a differential equation for the excursion
generating function, from which we obtain the two-term recurrence
and hence the Fuchs--Yu identity.

\section{The recurrence and its path interpretation}
\subsection{The two recurrences}
For $n\ge1$ and $0\le k\le n$, Lin et al.~\cite[Theorem~4.1]{lin} proved that
\begin{equation}\label{triple}
 b_{n,k}=\binom{2n+k}{n}f_{n,k}
 -\sum_{j=1}^n\sum_{\sigma=0}^k\sum_{m=0}^{\sigma}
 C_{n,k}(j,\sigma,m)b_{n-j,m},
\end{equation}
where
\[
 f_{n,k}=\frac{(n+k)!}{2^k k!(n-k)!}
\]
and
\[
 C_{n,k}(j,\sigma,m)=
 \frac{(j+k-\sigma)(n-j-m)!(k+2j-m-1)!}
 {2^{k-\sigma}(j-k+\sigma)!(k-\sigma)!j!(\sigma-m)!(n-j-\sigma)!}.
\]
The sum is restricted to $k-\sigma\le j$ and $\sigma\le n-j$.

We deduce the following theorem from~\eqref{triple}.
\begin{theorem}\label{main}
For $n\ge k\ge1$, we have
\begin{equation}\label{short}
 b_{n,k}=\frac{n-k+2}{2}b_{n,k-1}+
 \frac{2(2n+k-1)}{n-k+1}b_{n-1,k}.
\end{equation}
Moreover, the Fuchs--Yu identity holds:
\begin{equation}\label{fy}
 2^{n-k}a_{n,k}=(n-k+1)!\,b_{n,k},\qquad 0\le k\le n.
\end{equation}
\end{theorem}

\subsection{A weighted lattice path model}
We use the following elementary integration formula~\cite{eg}.
\begin{lemma}\label{cube}
Let $F(s_1,\ldots,s_r)$ be a symmetric, measurable and integrable function on $[0,t]^r$. Then
\[
 \int_{0<s_1<\cdots<s_r<t}F(s_1,\ldots,s_r)\,ds_1\cdots ds_r
 =\frac1{r!}\int_{[0,t]^r}F(s_1,\ldots,s_r)\,ds_1\cdots ds_r.
\]
\end{lemma}
\begin{proof}
The $r!$ orderings of the coordinates partition the cube into simplices up to a set of measure zero. By symmetry, the integral of $F$ is the same over each simplex.
\end{proof}

Consider a path starting at height $0$ with steps $+1$ and $-1$. If the path has length $r$, assign times $0<s_1<\cdots<s_r<t$ to its steps. Give an up-step at time $s$ weight $x+s$ and a down-step weight $1$. The weight of the path is the integral of the product of its step weights over this simplex. The empty path has weight $1$. Since a path of length $r$ contributes only powers of $t$ of degree at least $r$, all the series below are well defined as formal power series in $t$ with coefficients in $\mathbb R[x]$.

Let $P_h(t,x)$ be the sum of the weights of the nonnegative paths ending at height $h$. A nonnegative path ending at $0$ is called an excursion. If the $n$ up-steps of an excursion $\gamma$ occur in positions $i_1<\cdots<i_n$ among its $2n$ steps, then
\[
 W(\gamma)=\int_{0<s_1<\cdots<s_{2n}<t}
 (x+s_{i_1})\cdots(x+s_{i_n})\,ds_1\cdots ds_{2n}.
\]
Choosing the time variable from $k$ of the factors gives
\[
 \prod_{a=1}^n(x+s_{i_a})=\sum_{k=0}^n x^{n-k}
 \sum_{1\le a_1<\cdots<a_k\le n}s_{i_{a_1}}\cdots s_{i_{a_k}}.
\]
Each monomial in the inner sum has degree $k$. On setting $s_j=tu_j$, we obtain
\[
 \int_{0<s_1<\cdots<s_{2n}<t}s_{i_{a_1}}\cdots s_{i_{a_k}}\,ds_1\cdots ds_{2n}
 =t^{2n+k}\int_{0<u_1<\cdots<u_{2n}<1}u_{i_{a_1}}\cdots u_{i_{a_k}}\,du_1\cdots du_{2n}.
\]
For each excursion with $n$ up-steps, the coefficient of $x^{n-k}$ is therefore a constant times $t^{2n+k}$. We write
\begin{equation}\label{series}
 P_0(t,x)=\sum_{n\ge0}\sum_{k=0}^n\beta_{n,k}x^{n-k}\frac{t^{2n+k}}{(2n+k)!},
\end{equation}
where $\beta_{n,k}$ is independent of $x$ and $t$. The empty path gives $\beta_{0,0}=1$. For each $d\ge0$, only finitely many pairs $(n,k)$ satisfy $2n+k=d$.

\subsection{Decomposition at the last return from below}
If a path from $0$ to $0$ goes below $0$, the part after its last up-step from $-1$ to $0$ is an excursion, possibly empty.

\begin{lemma}\label{identify}
For $0\le k\le n$, we have $\beta_{n,k}=b_{n,k}$.
\end{lemma}
\begin{proof}
For $h\in\mathbb Z$, let $U_h(t,x)$ denote the total weight of
unrestricted paths from height $0$ to height $h$. Put
\[
g(s)=z(x+s)+z^{-1},
\]
where the two terms correspond to an up-step and a down-step,
respectively. For a path of length $r$, the exponent of $z$ in the
corresponding term of $g(s_1)\cdots g(s_r)$ is its final height.
Hence the generating function for unrestricted paths of length $r$
is
\[
\int_{0<s_1<\cdots<s_r<t}
g(s_1)\cdots g(s_r)\,ds_1\cdots ds_r.
\]
Since the integrand is symmetric in $s_1,\ldots,s_r$, Lemma~\ref{cube}
gives
\begin{align*}
\int_{0<s_1<\cdots<s_r<t}
\prod_{i=1}^r g(s_i)\,ds_1\cdots ds_r
&=\frac{1}{r!}\left(\int_0^t g(s)\,ds\right)^r\\
&=\frac{1}{r!}\left(z\left(xt+\frac{t^2}{2}\right)
+\frac{t}{z}\right)^r.
\end{align*}
Summing over $r\ge0$, with $r=0$ accounting for the empty path, gives
\begin{equation}\label{unrestricted}
 U_h(t,x)=[z^h]\exp\left(z\left(xt+t^2/2\right)+\frac tz\right).
\end{equation}
For each power of $t$, the coefficient is a Laurent polynomial in $z$ with polynomial coefficients in $x$.

In particular, a path ending at $0$ has equally many up-steps and down-steps. Hence
\[
 U_0(t,x)=[z^0]\exp\left(z\left(xt+\frac{t^2}2\right)+\frac tz\right)
 =\sum_{n\ge0}\frac{(xt+\frac{t^2}2)^n t^n}{(n!)^2}
 =\sum_{n\ge0}\frac{t^{2n}(x+\frac t2)^n}{(n!)^2}.
\]
The coefficient of $x^{n-k}t^{2n+k}/(2n+k)!$ is
\begin{equation}\label{first}
 \frac{(2n+k)!}{2^k n!\,k!\,(n-k)!}=\binom{2n+k}{n}f_{n,k},
\end{equation}
which is the first term on the right-hand side of~\eqref{triple}.

To compute $U_0(t,x)-P_0(t,x)$, fix the time $s$ of the last up-step from $-1$ to $0$. Any path from $0$ to $-1$ may precede this step. Including the step itself, we get the factor $(x+s)U_{-1}(s,x)$.

Measure time in the remaining excursion from $s$. An up-step at time $u=s+w$ has weight $x+u=(x+s)+w$. The excursion thus contributes the factor $P_0(t-s,x+s)$. Since the cut is unique and the two parts can be chosen independently for fixed $s$, integration over $s$ gives the renewal equation
\begin{equation}\label{renew}
 U_0(t,x)=P_0(t,x)+\int_0^t K(s,x)P_0(t-s,x+s)\,ds,
\end{equation}
where, by~\eqref{unrestricted}, the renewal kernel is
\begin{equation}\label{kernel}
 K(s,x)=(x+s)U_{-1}(s,x)
 =\sum_{j\ge1}\frac{s^{2j-1}(x+s)(x+s/2)^{j-1}}{j!(j-1)!}.
\end{equation}
In extracting the coefficient of $z^{-1}$ in~\eqref{unrestricted}, we have taken $j-1$ up-steps and $j$ down-steps. For $j\ge1$ and $0\le u\le j$, the coefficient of $x^{j-u}s^{2j+u-1}$ in the $j$th term of~\eqref{kernel} is, by the binomial theorem applied to $(x+s)(x+s/2)^{j-1}$,
\begin{equation}\label{kc}
 \frac{\binom{j-1}{u}+2\binom{j-1}{u-1}}{2^u j!(j-1)!}
 =\frac{j+u}{2^u j!(j-u)!\,u!}.
\end{equation}
Here $\binom ab=0$ for $b<0$ or $b>a$.

By~\eqref{series},
\[
 P_0(t-s,x+s)=\sum_{N\ge0}\sum_{m=0}^N
 \beta_{N,m}(x+s)^{N-m}\frac{(t-s)^{2N+m}}{(2N+m)!}.
\]
Substituting $(x+s)^{N-m}=\sum_v\binom{N-m}{v}x^{N-m-v}s^v$, we obtain
\[
 P_0(t-s,x+s)=\sum_{N\ge0}\sum_{m=0}^N\sum_{v=0}^{N-m}
 \beta_{N,m}\binom{N-m}{v}x^{N-m-v}s^v\frac{(t-s)^{2N+m}}{(2N+m)!}.
\]
The terms indexed by $(j,u)$ in the kernel expansion and by $(N,m,v)$ in this last sum contribute to the integral in~\eqref{renew} the quantity
\begin{equation}\label{integral}
 \beta_{N,m}\binom{N-m}{v}x^{N-m-v+j-u}
 \frac{j+u}{2^u j!(j-u)!\,u!}
 \int_0^t s^{2j+u-1+v}\frac{(t-s)^{2N+m}}{(2N+m)!}\,ds.
\end{equation}
We use the beta integral
\[
 \int_0^t s^A(t-s)^B\,ds=\frac{A!\,B!}{(A+B+1)!}t^{A+B+1}
\]
with $A=2j+u-1+v$ and $B=2N+m$. Since
\[
 A+B+1=2(j+N)+m+u+v,
\]
we put $n=j+N$ and $k=m+u+v$. Then~\eqref{integral} becomes
\[
 \beta_{N,m}\binom{N-m}{v}\frac{j+u}{2^u j!(j-u)!\,u!}
 \frac{(2j+u-1+v)!}{(2n+k)!}x^{N-m-v+j-u}t^{2n+k}.
\]
For fixed $n$ and $k$, set $\sigma=m+v$. Thus
\[
 N=n-j,\qquad u=k-\sigma,\qquad v=\sigma-m.
\]
The conditions
\[
 j\ge1,\quad N\ge0,\quad 0\le m\le N,\quad 0\le u\le j,\quad 0\le v\le N-m
\]
are equivalent to
\[
 1\le j\le n,\qquad \max\{0,k-j\}\le\sigma\le\min\{k,n-j\},\qquad 0\le m\le\sigma.
\]
The exponent of $x$ is
\[
 N-m-v+j-u=(n-j)-m-(\sigma-m)+j-(k-\sigma)=n-k.
\]
Thus the triple $(j,\sigma,m)$ contributes the following amount to the coefficient of $x^{n-k}t^{2n+k}/(2n+k)!$ in the integral in~\eqref{renew}:
\[
 \beta_{n-j,m}\binom{n-j-m}{\sigma-m}
 \frac{(j+k-\sigma)(k+2j-m-1)!}{2^{k-\sigma}j!(j-k+\sigma)!(k-\sigma)!}.
\]
Since $\binom{n-j-m}{\sigma-m}=\frac{(n-j-m)!}{(\sigma-m)!(n-j-\sigma)!}$, this is $C_{n,k}(j,\sigma,m)\beta_{n-j,m}$. The bounds $u\le j$ and $v\le n-j-m$ give precisely the restrictions $k-\sigma\le j$ and $\sigma\le n-j$ in~\eqref{triple}.

Comparing coefficients of $x^{n-k}t^{2n+k}/(2n+k)!$ in~\eqref{renew} and using~\eqref{first}, we obtain
\[
 \beta_{n,k}=\binom{2n+k}{n}f_{n,k}
 -\sum_{j=1}^n\sum_{\sigma=0}^k\sum_{m=0}^\sigma
 C_{n,k}(j,\sigma,m)\beta_{n-j,m}.
\]
Thus $\beta_{n,k}$ satisfies~\eqref{triple}. Since $j\ge1$ and $\beta_{0,0}=b_{0,0}=1$, induction on $n$ gives $\beta_{n,k}=b_{n,k}$.
\end{proof}

\section{Proof of Theorem~\ref{main}}
\subsection{A differential equation for excursions}
\begin{lemma}\label{system}
For all $h\ge0$,
\[
 \partial_tP_h=(x+t)P_{h-1}+P_{h+1},\qquad P_h(0,x)=\ind,
\]
where $P_{-1}=0$.
\end{lemma}
\begin{proof}
Suppose that the last step occurs at time $s$. A path ending at height $h$ arrives either from $h-1$ with weight $x+s$ or from $h+1$ with weight $1$. For $h=0$ only the latter is possible. Including the empty path and integrating over $s$, we obtain
\[
 P_h(t,x)=\ind+\int_0^t\big[(x+s)P_{h-1}(s,x)+P_{h+1}(s,x)\big]\,ds,\qquad h\ge0,
\]
where $P_{-1}=0$. Differentiating with respect to $t$ gives
\[
 \partial_tP_h=(x+t)P_{h-1}+P_{h+1}.
\]
At $t=0$ the empty path gives $P_0(0,x)=1$, and $P_h(0,x)=0$ for $h\ge1$.
\end{proof}

To obtain an equation for $P_0$, we use the following operators in $x$:
\[
 L=1+x\partial_x,\qquad M=\partial_x+\frac{x}{2}\partial_x^2.
\]
By the product rule,
\begin{equation}\label{operators}
 L(xf)-xLf=xf,\qquad M(xf)-xMf=Lf.
\end{equation}
\begin{lemma}\label{pdelemma}
The excursion generating function satisfies
\begin{equation}\label{pde}
 (1+x\partial_x)\partial_tP_0=\left(\partial_x+\frac{x}{2}\partial_x^2+2xt\right)P_0,
\end{equation}
or equivalently,
\begin{equation}\label{compact}
 L\partial_tP_0=(M+2xt)P_0.
\end{equation}
\end{lemma}
\begin{proof}
For $h\ge0$, set
\[
 E_h=L\partial_tP_h-MP_h-(h+1)xP_{h-1}-2xtP_h.
\]
Equation~\eqref{pde} is the assertion that $E_0=0$. We prove that $E_h=0$ for every $h$.

For $h\ge1$, expand $\partial_tE_h-(x+t)E_{h-1}-E_{h+1}$ using Lemma~\ref{system}. By~\eqref{operators}, the $L\partial_t$ terms reduce to $LP_{h-1}+x\partial_tP_{h-1}$. The first of these cancels with $-LP_{h-1}$ from the $-M$ terms. Differentiating the factor $-2xt$ leaves $-2xP_h$. We obtain
\begin{align*}
 \partial_tE_h-(x+t)E_{h-1}-E_{h+1}
 &=x\partial_tP_{h-1}-(h+1)x\partial_tP_{h-1}\\
 &\quad +hx(x+t)P_{h-2}+(h+2)xP_h-2xP_h\\
 &=-hx\partial_tP_{h-1}+hx(x+t)P_{h-2}+hxP_h\\
 &=-hx\big(\partial_tP_{h-1}-(x+t)P_{h-2}-P_h\big)\\
 &=0,
\end{align*}
where the last equality follows from Lemma~\ref{system} at height $h-1$. For $h=0$, we have $\partial_tP_0=P_1$, so
\[
 \partial_tE_0=L\partial_tP_1-MP_1-2xP_0-2xtP_1=E_1.
\]

At $t=0$, the only nonzero values of $P_h$ and $\partial_tP_h$ are $P_0(0,x)=1$ and $\partial_tP_1(0,x)=x$. Since $M1=0$ and $Lx=2x$, substitution gives $E_h(0,x)=0$ for every $h$.

The $E_h$ thus satisfy the same differential recurrence as the $P_h$, with zero initial values. If all coefficients through degree $r$ vanish for every $E_h$, the recurrence gives the same conclusion in degree $r+1$. Hence $E_h=0$ for every $h$, as desired.
\end{proof}

\subsection{Coefficient extraction and the Fuchs--Yu identity}
\begin{proof}[Proof of Theorem~\ref{main}]
By Lemma~\ref{identify}, we replace $\beta_{n,k}$ by $b_{n,k}$ in~\eqref{series}. Fix $n\ge1$ and $0\le k\le n$, and put $d=n-k$ and $r=2n+k$. We compare the coefficients of $x^dt^{r-1}/(r-1)!$ in~\eqref{compact}.

On the left, only the term $b_{n,k}x^dt^r/r!$ of $P_0$ contributes. Since
\[
 L(x^d)=(1+x\partial_x)x^d=(d+1)x^d,
\]
we have
\[
 L\partial_t\left(b_{n,k}x^d\frac{t^r}{r!}\right)
 =(d+1)b_{n,k}x^d\frac{t^{r-1}}{(r-1)!}.
\]

On the right, $M=\partial_x+\frac{x}{2}\partial_x^2$ lowers the degree in $x$ by one and leaves the degree in $t$ unchanged. For $k\ge1$, we therefore take the term $b_{n,k-1}x^{d+1}t^{r-1}/(r-1)!$ of $P_0$. Since
\[
 M(x^{d+1})=\frac{(d+1)(d+2)}2 x^d,
\]
the contribution of $MP_0$ is $\frac{(d+1)(d+2)}2 b_{n,k-1}$. For $k=0$, the monomial $x^{d+1}t^{r-1}$ does not occur in~\eqref{series}, in agreement with $b_{n,-1}=0$.

For $k<n$, multiplication of $b_{n-1,k}x^{d-1}t^{r-2}/(r-2)!$ by $2xt$ gives the contribution
\[
 2(r-1)b_{n-1,k}=2(2n+k-1)b_{n-1,k},
\]
which vanishes for $k=n$ by the convention $b_{n-1,n}=0$. Thus
\begin{equation}\label{coeff}
 (d+1)b_{n,k}=\frac{(d+1)(d+2)}2 b_{n,k-1}+2(2n+k-1)b_{n-1,k}.
\end{equation}
Dividing by $d+1=n-k+1$ gives~\eqref{short} for $1\le k\le n$. In particular, $b_{n,n}=b_{n,n-1}$. For $k=0$, equation~\eqref{coeff} gives
\[
 b_{n,0}=\frac{2(2n-1)}{n+1}b_{n-1,0},\qquad b_{0,0}=1,
\]
and hence $b_{n,0}=\operatorname{Cat}(n)=\binom{2n}{n}/(n+1)$.

Finally, by the rescaling in~\cite{lin}, equation~\eqref{short} and the boundary values above show that $2^{k-n}(n-k+1)!\,b_{n,k}$ satisfies the same recurrence and initial and boundary conditions as $a_{n,k}$. By uniqueness,
\[
 2^{n-k}a_{n,k}=(n-k+1)!\,b_{n,k},\qquad 0\le k\le n.\qedhere
\]
\end{proof}

\section*{Concluding remarks}
In this paper, we have derived the two-term recurrence for $b_{n,k}$
from the triple-sum recurrence of Lin et al.~\cite{lin}, thereby
answering Problem~5.2 of their paper. Our proof is based on a weighted
lattice path interpretation of the triple sum. By considering the last
return from below, we obtained an integral equation and showed that
the coefficients of the excursion generating function satisfy the
triple-sum recurrence. We then used the last-step decomposition of
nonnegative paths to derive a differential equation for the same
generating function. Comparing coefficients gave the two-term
recurrence, from which the Fuchs--Yu identity follows.
It would be interesting to see whether the same approach can be
applied to Young tableaux with other arrangements of walls.

\end{document}